\documentclass[11pt,reqno,a4paper]{amsart}

\usepackage[a4paper, margin=2.45cm]{geometry}

\usepackage[utf8]{inputenc}

\usepackage{comment}
\usepackage{tikz-cd}

\usepackage[all]{xy} 

\usepackage{pgfplots}
\pgfplotsset{compat=1.15}
\usepgfplotslibrary{fillbetween}
\usepackage{mathrsfs}

\usepackage{amsmath, amssymb, amsfonts, latexsym, mdwlist, amsthm, mathtools}
\usepackage{stmaryrd}
\usepackage{subfig}
\usepackage{graphicx}
\usepackage{wrapfig}
\usepackage{tikz-cd}

\usepackage[bookmarks, colorlinks, breaklinks, pdftitle={},
pdfauthor={A,P}]{hyperref}
\hypersetup{linkcolor=blue,citecolor=blue,filecolor=black,urlcolor=blue}

\makeatletter
\def\l@subsection{\@tocline{2}{0pt}{2.5pc}{5pc}{}}
\makeatother

\usepackage{etoolbox}
\makeatletter
\patchcmd{\@startsection}
{\@sect{#1}{\@m}}
{\@sect{#1}{\@M}}
  {}{}
\makeatother

\usepackage{tikz}
\usetikzlibrary{calc,trees,positioning,arrows,chains,shapes.geometric,%
    decorations.pathreplacing,decorations.pathmorphing,shapes,%
    matrix,shapes.symbols}

\DeclareMathOperator{\ev}{ev}

\def\cA{\ensuremath{\mathcal{A}}}

\def\cE{\ensuremath{\mathcal{E}}}

\def\cH{\ensuremath{\mathcal{H}}}

\def\cO{\ensuremath{\mathcal{O}}}

\DeclareMathOperator{\ch}{ch}

\usepackage{paralist}
\setdefaultenum{(a)}{(i)}{}{}
\usepackage{enumitem} 

\makeatletter
\newtheorem*{rep@theorem}{\rep@title}
\newcommand{\newreptheorem}[2]{%
\newenvironment{rep#1}[1]{%
 \def\rep@title{#2 \ref{##1}}%
 \begin{rep@theorem}}%
 {\end{rep@theorem}}}
\makeatother

\newtheorem{Thm}{Theorem}[section]
\newreptheorem{Thm}{Theorem}
\newtheorem{Prop}[Thm]{Proposition}

\newtheorem{Lem}[Thm]{Lemma}

\newreptheorem{Cor}{Corollary}

\newreptheorem{Con}{Conjecture}

\newtheorem{thm-int}{Theorem}

\theoremstyle{definition}

\def\Hom{\mathop{\mathrm{Hom}}\nolimits}

\def\Ext{\mathop{\mathrm{Ext}}\nolimits}

\def\ev{\mathop{\mathrm{ev}}\nolimits}

\def\id{\operatorname{id}}

\def\Langle{\big\langle}
\def\Rangle{\big\rangle}
\def\Od{\overline{\mathcal{O}_\Delta(1)\!}\,}
\def\Ol{\overline{\mathcal{O}_\ell(1)\!}\,}
\def\Oll{\overline{\mathcal{O}_{\ell'}(1)\!}\,}
\renewcommand\;{\hspace{.6pt}}

\newcommand{\op}{\operatorname}
\newcommand\C{\mathbb C}

\newcommand\cL{\mathcal L}
\newcommand\into{\hookrightarrow}
\renewcommand\({\big(}
\renewcommand\){\big)}
\newcommand\Wedge{\mbox{\Large $\wedge$}}

\DeclareMathOperator{\Sym}{Sym}
\newcommand{\Ku}{\mathcal Ku}

\newcommand\arXiv[1]{\href{http://arxiv.org/abs/#1}{arXiv:#1}}
\newcommand\mathAG[1]{\href{http://arxiv.org/abs/math/#1}{math.AG/#1}}

\title{A Fourier--Mukai kernel for Kemboi-Segal}
\author{Ashesh Bati, Patrick Luo and Richard P. Thomas}

\begin{document}
\begin{abstract}
 For $X$ a cubic fourfold with Kuznetsov category $\Ku(X)$, Kemboi and Segal gave an equivalence $D^b(F(X)) \xrightarrow{\sim} \operatorname{Sym}^2\Ku(X)$ using matrix factorisations. We give a geometric equivalence induced by a simple Fourier--Mukai kernel.
\end{abstract}
\maketitle

\section{Introduction}
Let $X\subset \mathbb{P}^5$ be a smooth complex cubic fourfold. Its derived category has a semi-orthogonal decomposition
$D^b(X)=\big\langle\Ku(X),\cO_X(-1),\cO_X,\cO_X(1)\big\rangle$,
where
$$
\Ku(X)\ :=\ \big\langle \mathcal{O}_X(-1), \mathcal{O}_X, \mathcal{O}_X(1)\big\rangle^{\perp}
$$
is  its \emph{Kuznetsov component}. It is a $K3$ category with a projection $\pi:D^b(X)\to\Ku$ left adjoint to the fully faithful embedding $\iota:\Ku\into D^b(X)$. Let $\Sym^2\Ku$ denote the equivariant category $(\Ku\boxtimes\Ku)^{S_2}$, where $S_2$ acts by swapping the factors.

There is a natural correspondence between the Fano variety $F(X)$ of lines in $X$ and $\Sym^2\Ku$, taking the point $[\ell]\in F(X)$ corresponding to the line $\ell\subset X$ to $\Sym^2(\pi\cO_\ell)$, \nolinebreak i.e.
\begin{equation}\label{guess}
\pi\cO_\ell\boxtimes\pi\cO_\ell\ \in\ (\Ku\boxtimes\Ku)^{S_2}
\end{equation}
with its obvious $S_2$ action. However this does not quite give a derived equivalence\footnote{$F(X)$ is the moduli space of objects $\pi\cO_\ell\in\Ku$ \cite[Proposition 5.5]{KM09} so $\Ext^*(\pi\cO_\ell,\pi\cO_\ell)=\C[0]\oplus T_\ell F(X)[-1]\oplus\C[-2]$. Taking $\Sym^2$ of the complex gives $\Ext^*(\pi\cO_\ell\boxtimes\pi\cO_\ell,\,\pi\cO_\ell\boxtimes\pi\cO_\ell)^{S_2}$ as
$$
\C[0]\ \oplus\ T_\ell F(X)[-1]\ \oplus\,\big(\Wedge^2T_\ell F(X)\oplus\C\big)[-2]\ \oplus\ T_\ell F(X)[-3]\ \oplus\ \C[-4]
$$
of dimensions $1,4,7,4,1$. For an equivalence we would need $\Wedge^*T_\ell F(X)$ of dimensions $1,4,6,4,1$.}
 so we would like to modify it by something universal, for all $X$. Up to direct sums, shifts, twisting by line bundles and projecting to $\Ku$ this leaves only $\cO_{X\times X}$ and the diagonal $\cO_{\Delta}$. After failing with the former, the latter suggests using the evaluation map
\begin{equation}\label{ev}
\cO_\ell^\vee\boxtimes\cO_\ell\,\xrightarrow{\ \op{ev}\ }\,\cO_\Delta,
\end{equation}
where $^\vee$ denotes derived dual. Since $\cO_\ell^\vee\cong\cO_\ell(1)[-3]$ we can make this $S_2$-symmetric by tensoring both sides with $\cO_{X\times X}(0,1)[3]$. Then projecting to $\Sym^2\Ku$ suggests trying
\begin{equation}
  \label{eq:kernel}
  \Phi_{\ell}\ :=\ (\pi\boxtimes\pi)\operatorname{Cone}\!\left(\cO_\ell(1)\boxtimes\cO_\ell(1)\,\xrightarrow{\ \ e\ \ }\,\cO_{\Delta}(1)[3]\right).
\end{equation}
We will see in \eqref{dg} below that $e$ is $S_2$ invariant so \eqref{eq:kernel} indeed lifts to $\Sym^2\Ku$.

\begin{Thm}
  There is an equivalence $D^b(F(X))\cong\Sym^2\Ku$ mapping $\cO_{[\ell]}$ to $\Phi_\ell$ \eqref{eq:kernel}.
\end{Thm}

By adjunction $e$ is equivalent to a horizontal map
\begin{equation}
\label{dg}
\xymatrix@R=8pt{
  \mathcal{O}_{\ell}(1)\otimes^L\mathcal{O}_{\ell}(1) \ar[dr]_{h^0}\ar[rr] && \mathcal{O}_X(1)[3]. \\
                                                                             & \mathcal{O}_{\ell}(2) \ar[ur]}
\end{equation}
For degree reasons the Homs to $\cO_X(1)[3]$ from $\cO_\ell(1)\otimes^L\cO_\ell(1)$ are the same as those from its $h^0=\cO_\ell(2)$, so up to scale $e$ (and indeed $\ev$ of \eqref{ev})
corresponds to
$$
1\ \in\ H^0(\cO_\ell)\ \cong\ H^0\(\cO^{\vee}_\ell(-1)[3]\)\ \cong\ \Hom\!\(\cO_\ell(2),\cO_X(1)[3]\).
$$
The $S_2$ action flips the tensor product while fixing $\cO_X(1)$ and $\cO_\ell(2)$, so both maps are invariant.

\subsection*{Fourier--Mukai Kernel}
We put the objects \eqref{eq:kernel} together in a family over $F(X)$. Let $\cL\subset X\times F(X)$ be the universal line. Taking fibre products over $F(X)$, consider
\begin{equation}\label{Kernel}
  \(\pi\boxtimes\pi\boxtimes \id_{F(X)\!}\)\op{Cone}\!\left(\cO^{}_{\!\cL}(1,0)\boxtimes^{}_{F(X)}\cO^{}_{\!\cL}(1,0)\,\xrightarrow{\ \ e\ \ }\,\cO^{}_{\Delta\times F(X)}(1,-1)[3]\right).
\end{equation}
Inside the brackets we work in $X\times X\times F(X)$ before projecting $D^b(X\times X\times F(X))\to \Ku\boxtimes\Ku\boxtimes D^b(F(X))$. Again by adjunction $e$ can be defined via the composition
$$
\cO^{}_{\!\cL}(1,0)\otimes^L\cO^{}_{\!\cL}(1,0)\,\xrightarrow{\ h^0\ }\,\cO^{}_{\!\cL}(2,0)\,\xrightarrow{\quad}\,\cO_{X\times F(X)}(1,-1)[3],
$$
where the last arrow is
$$
1\ \in\ H^0(\cO^{}_{\!\cL})\ \cong\ H^0\(\cO^{\vee}_{\!\cL}(-1,-1)[3]\)\ \cong\ \Hom\(\cO^{}_{\!\cL}(2,0),\cO_{X\times F(X)}(1,-1)[3]\).
$$
Thus \eqref{Kernel} has a natural $S_2$ linearisation, defining a Fourier--Mukai functor $\Phi:D^b(F(X))\to\Sym^2\Ku$. By construction its action on point sheaves $\Phi:\cO_{[\ell]}\mapsto\Phi_\ell$ recovers the objects \eqref{eq:kernel}. So now we know it exists, to prove $\Phi$ is an equivalence we can forget all about the kernel and work only with the objects \eqref{eq:kernel}; by the Bondal-Orlov orthonormality criterion  it is enough to prove they are orthonormal in the sense that
\begin{equation}
  \label{eq:criterion}
  \Ext^i_{X \times X}\(\Phi_{\ell}, \Phi_{\ell'}\)^{S_2}\ =\  
        \begin{cases}
            \mathbb{C} & \text{ if } \ell = \ell' \text{ and } i = 0, \\
            0 & \text{ if } \ell = \ell' \text{ and } i<0 \text{ or }i>4, \\
            0 & \text{ if }\ell \neq \ell',\ \forall\,i. 
        \end{cases}
\end{equation}
By \cite[Theorem 1.1]{LP19} this will imply that $\Phi$ is fully faithful. As it has both adjoints, and $\operatorname{Sym}^2\Ku$ has Serre functor $[4]$ and is indecomposable, this proves $\Phi$ is an equivalence. 

This gives a geometric proof of the result of Kemboi-Segal \cite{KS25}, which in turn proved a conjecture of Galkin \cite{Ga17}.

\subsection*{Acknowledgements} Thanks go to Soheyla Feyzbakhsh and Daniel Huybrechts. Maxim Brais also found a Fourier-Mukai equivalence, but one more complicated than \eqref{eq:kernel}. AB and PL were supported by the London School of Geometry and Number Theory. RPT was supported by a Royal Society research professorship.

\subsection*{AI disclosure} Our experimentation with corrections to the kernel \eqref{guess} described in the Introduction involved asking ChatGPT-5.6 Sol to compute the Exts of candidates. We did not spend much time trying to interpret its final working, but preferred to work out our own proof below.

\section{The proofs}

For $F\in D^b(X)$ or $D^b(X\times X)$ we denote by $\overline F$ the projection $\pi F\in\Ku$ (respectively $(\pi\boxtimes\pi)F\in\Ku\boxtimes\Ku$). So \eqref{eq:kernel} sits in the exact triangle
\begin{equation*}
 \Ol^{\boxtimes 2}\ \overset{e}{\longrightarrow}\ \Od[3]\ \longrightarrow\ \Phi_{\ell}.
\end{equation*} 
Taking RHoms from this triangle (horizontally) to the triangle for $\Phi_{\ell'}$ (vertically) gives the following $S_2$-equivariant diagram, in which we use $\langle\ ,\  \rangle$ to denote $R\operatorname{Hom}^{}_{\Ku\boxtimes\Ku}(\ ,\ )$.
\begin{equation}
  \label{eq:bigdiagram}
\begin{tikzcd}[row sep=13pt, column sep=15pt, ampersand replacement=\&] 
  \Langle\Phi_{\ell},\,\Od\Rangle[3] \dar \rar \&  \rar \Langle\;\Od,\,\Od\Rangle \rar["\circ e"] \&   \Langle\;\Ol^{\boxtimes2},\,\Od\Rangle[3] \\
  \Langle\Phi_{\ell}, \Phi_{\ell'}\Rangle \dar \\
\Langle\Phi_{\ell},\,\Oll^{\boxtimes2}\Rangle[1] \rar \& \Langle\;\Od,\,\Oll^{\boxtimes2}\Rangle[-2]\rar \& \Langle\;\Ol^{\boxtimes 2},\,\Oll^{\boxtimes 2}\Rangle[1].
\end{tikzcd}
\end{equation}
We simplify the top right hand term with the next Lemma. 
By \cite[Corollary~1.6]{HR16}\footnote{Notice the different normalisation; our $\Ku$ is their $\cA_X(-1)$.}  the Fourier-Mukai transform $\Phi_{(\iota\boxtimes\iota)\,\overline{\!K}}:D^b(X)\to D^b(X)$ is $\iota\circ\Phi_{\,\overline{\!K}}\circ\pi$ for some functor $\Phi_{\,\overline{\!K}}:\Ku\to\Ku$. Because $\iota$ and $\iota\boxtimes\iota$ are fully faithful it is usually safe to suppress them and think of objects of $\Ku$ or $\Ku\boxtimes\Ku$ as lying in $D^b(X)$ or $D^b(X\times X)$. 

\begin{Lem} \label{lem:key}
  There is an isomorphism, natural in  $A,\,B \in D^b(X)$ and $K \in D^b(X \times X)$,
  \begin{equation*}
    R\operatorname{Hom}^{}_{\Ku\boxtimes\Ku}(\,\overline{\!A}\boxtimes\,\overline{\!B},\,\overline{\!K}\;)\ \cong\ R\operatorname{Hom}^{}_{\Ku}\!\(\,\overline{\!B},\Phi_{\,\overline{\!K}}(\,\overline{\!A^\vee}\;)\).
  \end{equation*}
\end{Lem}
  
\begin{proof}
Let $\pi_i$ be the projection from $X\times X$ to its $i$th factor. By the adjunction $\pi_2^*\dashv R\pi^{}_{2*}$,
\begin{equation*}
R\Hom^{}_{X\times X}\!\(\pi_1^*A\otimes\pi_2^*B,\,\overline{\!K}\;\)\ \cong\ R\Hom^{}_X\!\(B,R\pi^{}_{2*}(\pi_1^*A^\vee\otimes\,\overline{\!K}\;)\).\qedhere
\end{equation*}
  \end{proof}
  
We apply this to $\,\overline{\!K}:=\Od$ which by \cite[Example 1.9(ii)]{HR16} is the Fourier-Mukai kernel for the \emph{rotation functor}\,---\,the equivalence of \cite[Corollary 3.18]{Ku15},
$$
\mathsf{O}\ :=\ \pi\(\iota(\ \ )\otimes \mathcal{O}_X(1)\):\ \Ku\ \xrightarrow{\ \sim\ }\ \Ku.
$$
\begin{itemize}
\item Since $\cO_\ell\in\langle\cO_X(1)\rangle^\perp$ we see $\op{Cone}\!\(\cO_\ell\to\overline{\!\cO_\ell}\,\)\in\Langle\cO_X(-1),\cO_X\Rangle$ so $\op{Cone}\!\(\cO_\ell(1)\to\overline{\!\cO_\ell}(1)\)$ is in $\Langle\cO_X,\cO_X(1)\Rangle$. Projecting to $\Ku$ gives $\Ol=\mathsf O\(\,\overline{\!\cO_\ell}\;\)$. Combined with Lemma \ref{lem:key} and $\cO_\ell(1)^\vee[3]\cong\cO_\ell$ this makes the top right corner of \eqref{eq:bigdiagram} into
\begin{equation}\label{OlOl}
\ \ \Langle\;\Ol^{\boxtimes2},\,\Od\Rangle[3]\,=\,\Langle\;\Ol,\mathsf O\(\,\overline{\!\cO_\ell(1)^\vee}[3]\)\Rangle\,=\,\Langle\;\mathsf O(\,\overline{\!\cO_\ell}\;),\mathsf O\(\,\overline{\!\cO_\ell}\;\)\Rangle\,=\,\Langle\,\overline{\!\cO_\ell},\,\overline{\!\cO_\ell}\;\Rangle.
\end{equation}
\item The top central term of \eqref{eq:bigdiagram} is the natural transformations of $\mathsf O$ to itself, which is $\op{HH}^*(\Ku)$ since $\mathsf O$ is an equivalence.
\item Serre duality in $\Ku\boxtimes\Ku$ makes the bottom central term dual to the top right\,---\,and so \eqref{OlOl}\,---\,on replacing $\ell$ by $\ell'$ and shifting. 
\item The bottom right hand term is $\Langle\;\Ol,\Oll\Rangle^{\otimes2}[1]$ by the K\"unneth formula.
\end{itemize}
Therefore the two rows of \eqref{eq:bigdiagram} are
\begin{align} \label{1}
&\Langle\Phi_{\ell},\,\Od\Rangle[3]\ \longrightarrow\ \op{HH}^*(\Ku)\ \longrightarrow\ \Langle\,\overline{\!\cO_\ell},\,\overline{\!\cO_\ell}\;\Rangle \\
\text{and}\quad&\Langle\Phi_{\ell},\,\Oll^{\boxtimes2}\Rangle[1]\ \longrightarrow\ \Langle\,\overline{\!\cO_{\ell'}\!}\,,\,\overline{\!\cO_{\ell'}\!}\,\Rangle^\vee[-3]\ \longrightarrow\ \Langle\;\Ol,\Oll\Rangle^{\otimes2}[1]. \label{2}
\end{align}

\subsection*{Orthonormal}
We can already prove the $\ell=\ell'$ case of the criterion \eqref{eq:criterion}.

\begin{Lem} \label{lemselfrhoms} $R\Hom_{\;\op{Sym}^2\Ku}(\Phi_{\ell}, \Phi_{\ell})$ is supported in degrees $[0,4]$; in degree 0 it is $\C\cdot\op{id}_{\Phi_{\ell}}$.
\end{Lem}

\begin{proof}
By \cite[Proposition 5.5]{KM09} $F(X)$ is a smooth moduli space of the simple objects $\overline{\mathcal{O}_\ell}$ in $\Ku$. Thus we know the last term of \eqref{1}, giving the exact triangle
\begin{equation} \label{22}
\Langle\Phi_{\ell},\,\Od\Rangle[3]\ \longrightarrow\ \mathbb{C} \oplus \mathbb{C}^{22}[-2]  \oplus \mathbb{C}[-4]\ \xrightarrow{\ \alpha\ }\ \C\oplus\mathbb{C}^4[-1] \oplus \mathbb{C}[-2].
\end{equation}
From the top line of \eqref{eq:bigdiagram} we see $\alpha$ is nonzero in degree 0, mapping $\id_{\Od}\mapsto e$. Thus $\Langle\Phi_{\ell},\,\Od\Rangle[3]$ is supported in degrees $[2,4]$.

The second term of \eqref{2} is supported in degrees $[1,3]$. The third is supported in $[-1,3]$ with $\C\cdot\!\(\!\op{id}_{\Ol}\!\)^{\otimes2}$ in degree $-1$. So the first term $\Langle\Phi_{\ell},\,\Oll^{\boxtimes2}\Rangle[1]$ is supported in degrees $[0,4]$ with $\C$ in degree 0. Substituting into \eqref{eq:bigdiagram} and taking $S_2$ invariants gives the result.
\end{proof}

\subsection*{Orthogonal}
When $\ell\ne\ell'$ we have to work harder.
We have seen the map $h^0(\alpha)$ in \eqref{22} is an isomorphism. We next study it in degree 2.

	\begin{Lem} \label{lem:leftconn}
The map $h^2(\alpha)$ of \eqref{22} is a surjection $\op{HH}^2(\Ku)\cong\C^{22}\to\C$. 
	\end{Lem}

	\begin{proof}
	Since $\alpha$ is the map $\circ e$ in \eqref{eq:bigdiagram} it maps $\eta\in\Ext^2\!\(\,\Od,\,\Od\;\)\cong\op{HH}^2(\Ku)$ to
	$$
	\eta\circ e\ \in\ \Ext^2\!\(\,\Ol^{\boxtimes2},\,\Od\;\)[3]\ \stackrel{\eqref{OlOl}}\cong\ \Ext^2\!\(\;\mathsf O\(\,\overline{\!\cO_\ell}\;),\mathsf O\(\,\overline{\!\cO_\ell}\;)\)\ \cong\ \Ext^2\!\(\,\overline{\!\cO_\ell},\,\overline{\!\cO_\ell}\;\).
	$$
	By the ``naturality in $K$" of Lemma \ref{lem:key} this fits into a commutative diagram
$$
\begin{tikzcd}[row sep=13pt, column sep=15pt]
e  \arrow[r, "\ \ \in", phantom] \arrow[d, mapsto] &
\Hom\!\(\,\Ol^{\boxtimes2},\,\Od[3]\)
    \arrow[r, "\raisebox{2.5ex}{$\stackrel{\eqref{OlOl}}{\cong}$}", phantom] \arrow[d, shorten <=-0.4em, "\eta\circ"] &
\Hom\!\(\;\mathsf O\(\,\overline{\!\cO_\ell}\;),\mathsf O\(\,\overline{\!\cO_\ell}\;)\)
    \arrow[r, "\cong", phantom] \arrow[d, shorten <=-0.2em, "(\Phi_\eta)\circ"] &
\Hom\!\(\,\overline{\!\cO_\ell},\,\overline{\!\cO_\ell}\;\) \arrow[d,shorten <=-0.2em, "(\Phi_{\mathsf O^{-1}(\eta)})\circ"] \\
\eta\circ e \arrow[r, "\in", phantom] &
\Ext^2\!\(\,\Ol^{\boxtimes2},\,\Od[3]\) \arrow[r, "\raisebox{2.5ex}{$\stackrel{\eqref{OlOl}}{\cong}$}", phantom] &
\Ext^2\!\(\;\mathsf O\(\,\overline{\!\cO_\ell}\;),\mathsf O\(\,\overline{\!\cO_\ell}\;)\)
    \arrow[r, "\cong", phantom] &
\Ext^2\!\(\,\overline{\!\cO_\ell},\,\overline{\!\cO_\ell}\;\)
\end{tikzcd}
$$	
where $\Phi_\eta:\mathsf O\to\mathsf O[2]$ is the natural transformation induced by the map $\eta:\Od\to\Od[2]$ of Fourier-Mukai kernels. Therefore the generator $\id$ in the top right hand corner corresponding to $e$ maps to 
$\Phi_\eta\(\,\overline{\!\cO_\ell}\,\):\mathsf O\(\,\overline{\!\cO_\ell}\,\)\to\mathsf O\(\,\overline{\!\cO_\ell}\,\)[2]$ in the central group on the bottom row and $\Phi_{\mathsf O^{-1}(\eta)}\(\,\overline{\!\cO_\ell}\,\)\in\Ext^2\!\(\,\overline{\!\cO_\ell},\,\overline{\!\cO_\ell}\,\)\cong\C$ on the right.

We want to show it is nonzero for some $\eta$.
Since the pairing $\operatorname{HH}^2(\Ku) \otimes \operatorname{HH}_0(\Ku) \to \operatorname{HH}_{-2}(\Ku) \cong \mathbb{C}$ is perfect there exists a class $\xi \in \operatorname{HH}^2(\Ku)$ pairing nontrivially with the nonzero Chern character of $\,\overline{\!\cO_\ell}$ in $\op{HH}_0(\Ku)$. That is, $\Langle \xi, \ch\!\(\,\overline{\!\cO_\ell}\,\)\Rangle \neq 0$ in $\operatorname{HH}_{-2}(\Ku)$.

  By \cite[Lemma 4.4]{Per22}, $\Langle \xi, \ch\!\(\,\overline{\!\cO_\ell}\,\)\Rangle$ is the image of the class $\Phi_\xi\(\,\overline{\!\cO_\ell}\,\) \in \Ext^2\!\(\,\overline{\!\cO_\ell}\,,\,\overline{\!\cO_\ell}\,\)$ induced by $\xi$ under the Hochschild trace\footnote{This class $\xi$ in $\operatorname{HH}^2(\Ku)$ corresponds to a deformation of $\Ku$, and $\Langle \xi, \ch\!\(\,\overline{\!\cO_\ell}\,\)\Rangle$ is the obstruction to deforming $\ch\!\(\,\overline{\!\cO_\ell}\,\)$ as an $\operatorname{HH}_0$ class along this deformation.} map
  \[
\Ext^2\!\(\,\overline{\!\cO_\ell},\,\overline{\!\cO_\ell}\,\)\ \longrightarrow\ \op{HH}_{-2}(\Ku)
  \]
  of \cite[Lemma 3.7]{Per22}. Therefore $\Phi_\xi\(\,\overline{\!\cO_\ell}\,\) \ne 0$, so taking $\eta=\mathsf O(\xi)$ gives the result. 
\end{proof}

The next two Lemmas will kill most of the rest of \eqref{22} when we take $S_2$ invariants.

\begin{Lem}
  \label{lem:hcaction}
The $S_2$ invariant part of $\op{HH}^2(\Ku)$ is one dimensional.
\end{Lem}

\begin{proof}
  By the additivity of Hochschild homology for both $D^b(X)=\Langle\Ku,\,^\perp\Ku\Rangle$ and ${}^\perp\Ku = \langle \mathcal{O}_X(-1), \mathcal{O}_X, \mathcal{O}_X(1)\rangle$,
        \[
        \operatorname{HH}_0(\Ku)\ =\ \frac{\operatorname{HH}_0(X)}{\operatorname{HH}_0({}^\perp\Ku)}\ \overset{\text{HKR}}{\cong}\ \frac{\bigoplus_pH^{p,p}(X)}{\langle \ch(\mathcal{O}_X(-1)), \ch(\mathcal{O}_X), \ch(\mathcal{O}_X(1))\rangle}\ \cong\ \frac{\bigoplus_p H^{p,p}(X)}{\mathbb{C}\langle e^{-h}, 1, e^h\rangle}\,,
      \] 
      where $h = c_1(\mathcal{O}_X(1))$.  In the second isomorphism the identification of the denominators is the Definition of the Hochschild Chern character of \cite[6.1]{CW10}, which corresponds to the ordinary Chern character under the HKR isomorphism. And by HKR again,
      $$
      \op{HH}_i(X)\ =\ \Ext^{4-i}_{X\times X}(\cO_\Delta,\omega_\Delta)\ \cong\ {\bigoplus}_pH^p\(\Wedge^{4-p-i}\nu^{}_\Delta\otimes\omega^{}_\Delta\)\ \cong\ {\bigoplus}_pH^p\(\Omega^{p+i}_\Delta\)
      $$
the generator of $S_2$ acts as $-1$ on $\nu^{}_\Delta$ and so as $(-1)^{4-p-i}=(-1)^{p+i}$ on $H^{p+i,p}(X)$. In particular on $\langle e^{-h}, 1, e^{h}\rangle$, it swaps $e^{\pm h}$ with 1-dimensional anti-invariant subspace, while the anti-invariant subspace $H^{1,1}\oplus H^{3,3}$ of $\bigoplus_p H^{p,p}(X)$ is 2-dimensional. Thus $\op{HH}_0(\Ku)$ has 1-dimensional \emph{anti-invariant} subspace. But the perfect pairing 
      \[
        \operatorname{HH}^2(\Ku) \otimes \operatorname{HH}_0(\Ku) \,\longrightarrow\, \operatorname{HH}_{-2}(\Ku)\ \cong\ \operatorname{HH}_{-2}(X) \,\overset{\text{HKR}}{\cong}\,H^{1,3}(X)
      \]
gives an isomorphism $\operatorname{HH}^2(\Ku)\cong\op{HH}_0(\Ku)^*$ \emph{tensored with the nontrivial $S_2$ action on $H^{1,3}(X)\cong\C$}. Thus $\op{HH}^2(\Ku)^{S_2}\cong\C$.
\end{proof}

\begin{Lem}
  \label{lem:extaction}
The $S_2$ action on $\Ext^i\!\(\,\overline{\!\cO_\ell},\,\overline{\!\cO_\ell}\,\)$ is by $(-1)^i$.
\end{Lem}
\begin{proof}
 Since $F(X)$ is the moduli space of both the simple objects $\mathcal{O}_{\ell}\in D^b(X)$ \cite[Lemma 6.2]{KM09} and the simple objects $\,\overline{\!\cO_\ell}\in\Ku$ \cite[Proposition 5.5]{KM09}, it follows that
  \[
    \Ext^i(\mathcal{O}_{\ell}, \mathcal{O}_{\ell})\ \longrightarrow\ \Ext^i\!\(\,\overline{\!\cO_\ell},\,\overline{\!\cO_\ell}\,\)
  \]
  is an isomorphism in degrees $0$ and $1$. By taking cup products of $\Ext^1$ classes (which generate $\Ext^2\!\(\,\overline{\!\cO_\ell},\,\overline{\!\cO_\ell}\,\)$ in the $K3$ category $\Ku$) it follows it is a surjection in degree $2$.

Repeating the argument \eqref{OlOl} in $X\times X$ using $\mathcal{O}_{\ell}^{\vee} \cong \mathcal{O}_{\ell}(1)[-3]$ again gives 
$$
\begin{tikzcd}[row sep=13pt]
  \operatorname{Ext}^{i+3}_{X \times X}(\cO_\ell(1)\boxtimes\cO_\ell(1), \mathcal{O}_\Delta(1)) \ar[d,shorten <=-.3em]\ar[r,phantom,"\ \cong"] & \operatorname{Ext}^i_X(\mathcal{O}_{\ell}, \mathcal{O}_{\ell}) \ar[d,shorten <=-.1em] \\
\Ext^{i+3}_{\Ku\boxtimes\Ku}\!\(\,\Ol\boxtimes\Ol,\,\Od\;\) \ar[r,phantom,"\raisebox{2.5ex}{$\stackrel{\eqref{OlOl}}{\cong}$}"] & \Ext^i_{\Ku}\!\(\,\overline{\!\cO_\ell},\,\overline{\!\cO_\ell}\;\)
\end{tikzcd}
$$
with $S_2$ acting by flipping the factors in the left hand column.  So it is enough to show the action is by $(-1)^i$ in the top left hand corner for $0\le i\le2$, since $\Ext^{>2}\!\(\,\overline{\!\cO_\ell},\,\overline{\!\cO_\ell}\,\)=0$.

We compute $\cE xt^*(\cO_\ell \boxtimes \cO_\ell, \mathcal{O}_\Delta)$ locally by writing $\ell$ as the zero locus of a regular section $s$ of a bundle $V$, and $\ell \times \ell$ as the vanishing of  $s\boxplus s$ of $V \boxplus V$, giving the Koszul resolution $\(\Wedge^\bullet(V^*\boxplus V^*),\,\lrcorner\;(s\boxplus s)\)$ of $\cO_\ell\boxtimes\cO_\ell$. Taking $\cH om$s to $\cO_\Delta$ gives
\[
R\mathcal{H}om(\mathcal{O}_{\ell \times \ell}, \mathcal{O}_\Delta)\ \cong\  \(\Delta_*\Delta^* \Wedge^{\bullet}(V \boxplus V),\,\wedge(s,s)\)\ \cong\ \Delta_*\(\Wedge^{\bullet}(V \oplus V),\,\wedge(s,s)\).
\] 
The $S_2$ action swaps the two factors of $V \oplus V\!$, making it the sum $V_+\oplus V_-$ of the invariant diagonal copy  $V_+$ of $V$ and the anti-invariant $V_-\cong V$ antidiagonal copy. Since $(s,s)$ factors through $V_+$,
\[
  \(\Wedge^\bullet(V \oplus V),\,\wedge(s,s)\)\ \cong\ 
  \(\Wedge^\bullet V_+,\,\wedge\;s\)\otimes\(\Wedge^\bullet V_-,0\)\ \cong\ 
\cO_\ell^\vee\otimes\(\Wedge^\bullet V_-,0\).
\]
Now $\cO_\ell^\vee\cong\cO_\ell(1)[-3]$ and $V_-|^{}_\ell\cong V|^{}_\ell\cong\nu^{}_{\ell/X}$ with $S_2$ acting through $(-1)$. Therefore we have $\cE xt^{i+3}(\mathcal{O}_{\ell \times \ell}, \mathcal{O}_\Delta(-1))\cong\Wedge^i\nu^{}_{\ell/X}$ with $S_2$ action $(-1)^i$. Since $\ell$ is a curve the $H^i(\cE xt^j)\Longrightarrow\Ext^{i+j}$ spectral sequence has no differentials and
\[
  \operatorname{Ext}^{i+3}(\mathcal{O}_{\ell \times \ell}, \mathcal{O}_\Delta(-1))\ \cong\ H^0(\Wedge^i\nu^{}_{\ell/X}) \oplus H^1(\Wedge^{i - 1} \nu^{}_{\ell/X}).
\] 
For $i \leq 2$, the second summand vanishes, so $S_2$ acts through $(-1)^i$ as required.
\end{proof}

\begin{Prop}
 If $\ell \neq \ell'$ then $R\Hom_{\op{Sym}^2\Ku}(\Phi_{\ell}, \Phi_{\ell'})=0$.
 \end{Prop}
 
\begin{proof}
We take $S_2$ invariants in \eqref{eq:bigdiagram}. The top row is the $S_2$ invariant part of \eqref{22}. The two copies of $\C$ in degree 0 cancel as in Lemma \ref{lemselfrhoms}. By Lemmas \ref{lem:hcaction} and \ref{lem:extaction} there are two copies of $\C$ in degree 2; these also cancel by Lemma \ref{lem:leftconn}. Thus we are left with the top left hand corner of  \eqref{eq:bigdiagram} being $\Langle\Phi_{\ell},\,\Od\Rangle^{S_2}[3]\cong\op{HH}^4(\Ku)[-4]\cong\C[-4]$.

Recall from \eqref{2} that the bottom row is the $S_2$ invariant part of
$$
\Langle\Phi_{\ell},\,\Oll^{\boxtimes2}\Rangle[1]\ \longrightarrow\ \Langle\,\overline{\!\cO_{\ell'}\!}\,,\,\overline{\!\cO_{\ell'}\!}\,\Rangle^\vee[-3]\ \longrightarrow\ \Langle\;\Ol,\Oll\Rangle\otimes\Langle\;\Ol,\Oll\Rangle[1].
$$
By Lemma \ref{lem:extaction} the central term is $\C[-1]\oplus\C[-3]$. Since $\Ol,\,\Oll\in\Ku$ are distinct stable objects of a four dimensional moduli space they have $\chi\(\,\Ol,\Oll\;\)=2-4=-2$ and Exts only in degree 1. Recalling the derivation of the last term via the K\"unneth formula shows $S_2$ acts by swapping the tensor factors, under which $\Ext^1$ classes anticommute. Therefore it is
$$
\(\C^2[-1]\otimes\C^2[-1]\)^{S_2}[1]\ =\ \(\Wedge^2\C^2\)[-1]\ \cong\ \C[-1].
$$
Thus the $S_2$-invariant part of the vertical exact triangle of \eqref{eq:bigdiagram} is
$$
\C[-4]\ \longrightarrow\ \Langle\Phi_{\ell}, \Phi_{\ell'}\Rangle^{S_2}\ \longrightarrow\ \op{Cocone}\!\Big(\C[-1]\oplus\C[-3]\xrightarrow{\,(\beta,0)\,}\C[-1]\Big)
$$
for some map $\beta$, with $\Langle\Phi_{\ell}, \Phi_{\ell'}\Rangle^{S_2}$ supported in degrees $[1,4]$. By symmetry, swapping $\ell$ and $\ell'$ and using Serre duality this means it is supported in degrees $[0,3]$. Thus $h^4=0$ so the connecting map from the $\C[-3]$ on the right surjects onto the $\C[-4]$ on the left and in fact $\Langle\Phi_{\ell}, \Phi_{\ell'}\Rangle^{S_2}$ is supported in $[1,2]$. Again by symmetry and Serre duality this means it is supported in $[2,3]$ so $h^1=0$ and $\beta$ is an injection. Therefore in fact $\Langle\Phi_{\ell}, \Phi_{\ell'}\Rangle^{S_2}=0$.
\end{proof}

\end{document}